\documentclass[11pt]{article}
\usepackage[utf8]{inputenc}
\usepackage{hyperref}
\usepackage{amsmath}
\usepackage{amsthm}
\usepackage{amssymb}
\usepackage{authblk}
\usepackage{cite}
\usepackage{lipsum}
\usepackage{geometry}
\usepackage{enumerate}
\usepackage{array}
\usepackage{multicol}
\usepackage{multirow}
\usepackage{xcolor}
\usepackage{kotex}
\usepackage{makecell}
\newtheorem{theorem}{Theorem}[section]
\numberwithin{theorem}{section}
\newtheorem{lemma}[theorem]{Lemma}
\newtheorem{defi}[theorem]{Definition}
\newtheorem{corollary}[theorem]{Corollary}
\newtheorem{prop}[theorem]{Proposition}

\DeclareMathOperator{\tr}{Tr}

\newcommand{\Max}{\displaystyle \max}

\newcommand{\Frac}{\displaystyle \frac}
\newcommand{\F}{\mathbb F}

\newcommand{\Fp}{\mathbb{F}_{p}}
\newcommand{\Fq}{\mathbb{F}_{q}}
\newcommand{\Fpn}{\mathbb{F}_{p^n}}

\newcommand{\Fqmul}{\mathbb{F}_{q}^*}

\begin{document}

\title{Polynomials with Low Boomerang Uniformity from PN Functions}
\author{ Namhun Koo$^1$\thanks{Corresponding author}, Soonhak Kwon$^{2,3}$, Minwoo Ko$^2$, Byunguk Kim$^2$\\
	\small{\texttt{ Email: komaton@skku.edu, shkwon@skku.edu, minwoo1403@skku.edu, kbu0923@g.skku.edu}}\\
	\small{$^1$Institute of Basic Science, Sungkyunkwan University, Suwon, Korea}\\
	\small{$^2$Department of Mathematics, Sungkyunkwan University, Suwon, Korea}\\
	\small{$^3$Applied Algebra and Optimization Research Center, Sungkyunkwan University, Suwon, Korea}
}

\date{}
\maketitle

\begin{abstract}
	Recent studies have shown that functions of the form $x^r(1+\chi(x))$ over finite fields of odd characteristic can exhibit very low boomerang uniformity, where $\chi$ denotes the quadratic character. In this paper, we extend these studies beyond power functions. Let $q\equiv3\pmod4$ and let $f$ be an even perfect nonlinear (PN) function over $\Fq$ with $f(0)=0$. We prove that the function $F(x)=f(x)(1+\chi(x))$ has boomerang uniformity at most $2$. Moreover, we show that $F$ is locally almost perfect nonlinear (locally-APN) by proving that $\delta_F(a,0)=(q+1)/4$ and $\delta_F(a,b)\le2$ for all $a,b\in\Fqmul$. We also investigate the differential and boomerang spectra of $F$ through computational experiments for several known classes of even PN functions. For the tested field sizes, we use the differential spectrum, which is invariant under Carlet--Charpin--Zinoviev (CCZ) equivalence, to	distinguish several of the resulting functions from every function of the form $x^r(1+u\chi(x))$ over the same field. Furthermore, we provide explicit examples showing that linearly equivalent even PN functions do not necessarily yield CCZ-equivalent functions under our construction.
	
	\bigskip
	\noindent \textbf{Keywords.} Perfect Nonlinear Functions, Differential Uniformity,  Boomerang Uniformity, Locally APN Functions.
	
	\bigskip
	\noindent \textbf{Mathematics Subject Classification(2020)} 94A60, 11T06
\end{abstract}

\section{Introduction}

Throughout this paper, let $q=p^n$ be an odd prime power, and denote by $\Fq$ the finite field with $q$ elements and by $\Fqmul$ its multiplicative group. Two important cryptographic criteria for functions over finite fields are differential uniformity and boomerang uniformity, which are associated with resistance to differential and boomerang attacks, respectively.

Differential uniformity, introduced by Nyberg \cite{Nyb94}, is defined in terms of the number of solutions to a differential equation.

\begin{defi}
	Let $F:\Fq\to\Fq$ be a function. For $a\in\Fqmul$ and $b\in\Fq$, let
	\[
	\delta_F(a,b)=\#\{x\in\Fq:F(x+a)-F(x)=b\}.
	\]
	The \textbf{differential uniformity} of $F$ is
	\[
	\delta_F=\max_{a\in\Fqmul,\ b\in\Fq}\delta_F(a,b).
	\]
\end{defi}

A function $F$ is called \emph{perfect nonlinear (PN)} if $\delta_F=1$, and \emph{almost perfect nonlinear (APN)} if $\delta_F=2$.

To evaluate resistance to boomerang attacks\cite{Wag99}, the notion of boomerang uniformity was introduced through the boomerang connectivity table (BCT). Originally defined for permutations\cite{CHP+18}, this notion was later extended to arbitrary functions\cite{LQSL19}, including non-permutations.

\begin{defi}
	For a function $F:\Fq\to\Fq$ and $a,b\in\Fqmul$, let $\beta_F(a,b)$ denote the number of ordered pairs $(x,y)\in\Fq^2$ satisfying
	\begin{equation}\label{BU_system}
		F(x)-F(y)=F(x+a)-F(y+a)=b.
	\end{equation}
	The \textbf{boomerang uniformity} of $F$ is defined as
	\[
	\beta_F=\max_{a,b\in\Fqmul}\beta_F(a,b).
	\]
\end{defi}

In recent years, functions of the form
\begin{equation*}\label{Fru}
	F_{r,u}(x)=x^r(1+u\chi(x))
\end{equation*}
have attracted considerable interest due to their differential and boomerang properties, where $\chi(x)=x^{\frac{q-1}{2}}$ denotes the quadratic character on $\Fq$. Among these functions, the special case $u=1$, namely $F_r(x)=x^r(1+\chi(x))$, has been investigated for several choices of $r$. In particular, previous studies have identified classes of such functions that are locally-APN and have very low boomerang uniformity \cite{LWZ24,MW25,KK26a,KKKK26a}. In our previous work \cite{KKKK27}, we established a general criterion for the function $F_r(x)=x^r(1+\chi(x))$ to have low boomerang uniformity when $q\equiv3\pmod4$. Specifically, suppose that an exponent $r$ satisfies $\gcd(r,q-1)\mid 2$ and, for every $b\in\Fqmul$, the equation
$
(x+1)^r-x^r=b
$
has at most one solution satisfying $\chi(x)=\chi(x+1)=1$. Then $F_r$ satisfies
$$
\delta_{F_r}(1,0)=\frac{q+1}{4},\qquad
\delta_{F_r}(1,b)\le2 \quad (b\in\Fqmul), \qquad \beta_{F_r} \le 2.
$$
Furthermore, several classes of exponents satisfying these conditions were identified, including those corresponding to known PN power functions.

PN functions have also served as a starting point for other constructions of functions with low boomerang uniformity. In our recent works \cite{KK26b,KKKK26b}, we obtained APN functions with boomerang uniformity one through different modifications of PN functions. Motivated by these results and our previous work \cite{KKKK27}, we investigate whether the construction $x^r(1+\chi(x))$ can be generalized by replacing the power function $x^r$ with an even PN function.

In this paper, we show that if $f$ is an even PN function over $\Fq$ with $q\equiv3\pmod4$ and $f(0)=0$, then the function
$$
F(x)=f(x)(1+\chi(x))
$$
is locally-APN with boomerang uniformity at most $2$. More precisely, we prove that
\begin{equation}\label{delF}
	\delta_F(a,0)=\frac{q+1}{4},\qquad
	\delta_F(a,b)\le2
\end{equation}
for all $a,b\in\Fqmul$. Our proofs rely on some structural properties of even PN functions. Note that our construction applies to all Dembowski--Ostrom (DO) PN functions as well as the Coulter--Matthews PN power functions \cite{CM97}.

In addition to these theoretical results, we investigate the differential and boomerang spectra of $F$ through computational experiments using several known classes of even PN functions. The computational results also establish that, for the tested field sizes, several of the resulting functions are CCZ-inequivalent to functions of the form $F_{r,u}(x)=x^r(1+u\chi(x))$. Moreover, we provide explicit examples showing that linearly equivalent even PN functions do not necessarily yield CCZ-equivalent functions under our construction.

The rest of this paper is organized as follows. Section~\ref{sec_pre} provides the necessary preliminaries for our results. In Section~\ref{sec_main result}, we show that if $f$ is an even PN function with $f(0)=0$ and $q\equiv3\pmod{4}$, then the function $F(x)=f(x)(1+\chi(x))$ is locally-APN with boomerang uniformity at most $2$ and differential uniformity $(q+1)/4$. Section~\ref{sec_experiments} presents computational results on the differential and boomerang spectra of $F$ for several known classes of even PN functions, along with results on linear equivalence and CCZ-inequivalence. Finally, Section~\ref{sec_conclusion} concludes the paper.

\section{Preliminaries}\label{sec_pre}

For power functions $F(x)=x^r$, we can easily see that 
\begin{equation*}
	\delta_F(a,b) = \delta_F\left(1,\Frac{b}{a^r}\right).
\end{equation*}
Thus, it is sufficient to study the values $\delta_F(1,b)$.
This reduction property motivates the notion of locally-APN functions, originally introduced for power functions in even characteristic~\cite{BCC11} and later extended to odd characteristic in~\cite{HLX+23}, where a power function $F$ is called locally-APN if
\begin{equation}\label{locallyapn_def}
	\Max_{b\in \Fpn\setminus \Fp}\delta_F(1,b)= 2.
\end{equation}
Consider functions $F$ satisfying the following reduction property:
\begin{equation}\label{locallyapn_cordef_eqn}
	\delta_F(a,b)=\delta_F(1,g_a(b))\text{ for all }b\in\Fq,
\end{equation}
where $g_a$ permutes $\Fq$ for each $a\in\Fqmul$. When $q\equiv3\pmod4$, the functions $F_{r,u}$ satisfy this property; see \cite[Lemma~11]{MW25}. Hence, the definition of locally-APN functions given in \eqref{locallyapn_def} extends naturally to this family. However, such a reduction property does not hold for general functions.
Recently, Kaspers and Pott \cite{KP26} introduced a notion of
locally-APN functions for arbitrary functions in characteristic $2$,
including functions that do not satisfy
\eqref{locallyapn_cordef_eqn}.
Motivated by their definition, we adopt the following more general notion of locally-APN functions in odd characteristic.

\begin{defi}\label{locallyapn_general_def}
	Let $F$ be a function on $\Fpn$. Then, $F$ is called \textbf{locally-APN}, if for any $a\in \Fqmul$, there exists a set $B_a \subset \Fq$ with $|B_a|\le p$ such that
	\begin{equation*}
		\delta_F(a,b)\le 2
	\end{equation*}
	for all $b\in \Fq \setminus B_a$.
\end{defi}

We next recall several well-known equivalence relations for functions over finite fields.

\begin{defi}
	Let $F,F'$ be two functions on $\Fq$.\\
	(i) $F$ and $F'$ are \textbf{affine (linearly) equivalent} if there exist affine (linear) permutations $A_1,A_2$ on $\Fq$ such that $F'=A_1\circ F\circ A_2$.\\
	(ii) $F$ and $F'$ are \textbf{extended affine (EA) equivalent} if there exist affine permutations $A_1,A_2$ and an affine function $A_3$ on $\Fq$ such that $F'=A_1\circ F\circ A_2+A_3$.\\
	(iii) $F$ and $F'$ are \textbf{CCZ-equivalent} \cite{CCZ98} if there exists an affine permutation of $\Fq\times\Fq$ mapping the graph $\{(x,F(x)):x\in\Fq\}$ onto the graph $\{(x,F'(x)):x\in\Fq\}$.
\end{defi}

Affine equivalence is a special case of EA-equivalence, which in turn implies CCZ-equivalence. It is well known that the differential spectrum is invariant under CCZ-equivalence, whereas the boomerang spectrum is invariant under affine equivalence.

A function $f$ on $\Fq$ is called even if $f(-x)=f(x)$ for all $x\in\Fq$.
We now recall some structural properties of even PN functions satisfying $f(0)=0$, which will be useful in proving our main results.

\begin{lemma}\label{KK26b_lemma}
	Let $f$ be an even PN function on $\Fq$ with $f(0)=0$.\\
	(i) \cite[Lemma~2.1]{KK26b} The function $f$ is 2-to-1.\\
	(ii) \cite[Lemma~2.2(i)]{KK26b} Suppose that $q>3$. For $y\in\Fq$, let $f^{-1}(y)=\{x\in\Fq:f(x)=y\}$. Then,
	$$
	\#f^{-1}(-y)=\chi(-1)\cdot\#f^{-1}(y)+1-\chi(-1).
	$$
\end{lemma}

The following property is a consequence of \cite[Corollary 2.4]{WQWX07} and was also established for DO PN functions in \cite[Proposition~2.3]{KKKK26b}. For completeness, we give a short proof using the preceding lemma. 

\begin{prop}\label{NS_lemma}
	Let $q\equiv 3\pmod{4}$ and let $f$ be an even PN function on $\Fq$ with $f(0)=0$. Then, $f(x)+f(y)=0$ implies $x=y=0$. 
\end{prop}

\begin{proof}
	When $q=3$, we have $f(1)=f(-1)\ne0$ by Lemma~\ref{KK26b_lemma}(i), and hence the assertion follows immediately. Suppose that $q>3$ and $f(x)+f(y)=0$. Assume that $x\ne0$ and put $t=f(x)$. By Lemma~\ref{KK26b_lemma}(i), we have $t\ne0$ and $\#f^{-1}(t)=2$. Since $\chi(-1)=-1$, Lemma~\ref{KK26b_lemma}(ii) implies
	$$
	\#f^{-1}(-t)=2-\#f^{-1}(t)=0,
	$$
	which contradicts $f(y)=-t$. Hence, $x=0$, and consequently $f(y)=0$, implying $y=0$.
\end{proof}

Using the above results, we obtain the following properties of $F(x)=f(x)(1+\chi(x))$, which will play an important role in the proofs of our main results in the next section.

\begin{corollary}\label{NS_corollary}
	Let $q\equiv3\pmod4$ and let $F(x)=f(x)(1+\chi(x))$, where $f$ is an even PN function on $\Fq$ with $f(0)=0$. Let $S\subset\Fq$ be the set of all nonzero squares in $\Fq$. Then,\\
	(i) $F$ is injective on $S$.\\
	(ii) For every $y\in\Fqmul$, exactly one of $y\in F(S)$ and $-y\in F(S)$ holds.
\end{corollary}
\begin{proof}
	(i) Let $x_1,x_2\in S$. If $F(x_1)=F(x_2)$, then $2f(x_1)=2f(x_2)$, and hence $f(x_1)=f(x_2)$. Since $f$ is even and 2-to-1 by Lemma~\ref{KK26b_lemma}(i), we have $x_1=\pm x_2$. Since $\chi(x_1)=\chi(x_2)=1$ and $\chi(-1)=-1$, we have $x_1=x_2$.
	
	\medskip
	\noindent (ii) Suppose that there exist $x_1,x_2\in S$ such that $F(x_1)=-F(x_2)$. Then, we have $f(x_1)+f(x_2)=0$, which contradicts Proposition~\ref{NS_lemma}. Hence, $F(S)\cap(-F(S))=\emptyset$. By (i), we have
	$$
	\#(F(S)\cup(-F(S)))=2\#S=q-1.
	$$
	Since $0\notin F(S)$, we obtain $F(S)\cup(-F(S))=\Fqmul$, which completes the proof.
\end{proof}

We denote 
\begin{equation*}
	S_{ij}(a)=\{x\in \Fq : \chi(x)=(-1)^i, \chi(x+a)=(-1)^j\},
\end{equation*}
where $i,j \in \{0,1\}$.

\begin{lemma}\label{Sset num of elts_lemma}~\cite{Dic35} If $q\equiv 3\pmod{4}$, then $\#S_{00}(1) = \#S_{11}(1)=\frac{q-3}{4}$.
\end{lemma}

\begin{prop}\label{Sset num of elts}
	If $q\equiv 3\pmod{4}$, then  $\#S_{11}(a)=\frac{q-3}{4}$ for all $a\in \Fqmul$.
\end{prop}
\begin{proof}
	Observe that
	\begin{align*}
		\#S_{11}(a) &= \#\{x\in \Fq : \chi(x)=\chi(x+a)=-1\} = \#\{t\in \Fq : \chi(at)=\chi(at+a)=-1\} \\
		&= \#\{t\in \Fq : \chi(t)=\chi(t+1)=-\chi(a)\}.
	\end{align*}
	Thus, $\#S_{11}(a)=\#S_{00}(1)$ if $\chi(a)=-1$, and $\#S_{11}(a)=\#S_{11}(1)$ if $\chi(a)=1$. The assertion now follows from Lemma~\ref{Sset num of elts_lemma}.
\end{proof}

\section{Boomerang and Differential Properties of $F$}\label{sec_main result}

In this section, we investigate the boomerang and differential properties of $F(x)=f(x)(1+\chi(x))$ constructed from even PN functions. Throughout this section, let $S$ denote the set of all nonzero squares in $\Fq$.

We first establish an upper bound on the boomerang uniformity of $F$.

\begin{theorem}\label{BU_theorem}
	Let $q\equiv 3\pmod{4}$ and let 
	$$F(x) = f(x)(1+\chi(x))$$ 
	be a function on $\Fq$ where $f(x)$ is an even PN function on $\Fq$ with $f(0)=0$. Then $\beta_F \le 2$.
\end{theorem}
\begin{proof}
	Let $a,b\in \Fqmul$. Since $(X,Y)$ is a solution of \eqref{BU_system} if and only if $(Y,X)$ is a solution of 
	$$
	F(x)-F(y) = F(x+a)-F(y+a)=-b,
	$$
	we obtain $\beta_F(a,b) = \beta_F(a,-b)$. By Corollary \ref{NS_corollary}(ii), without loss of generality, suppose that $b\in F(S)$. If $x\in\Fq\setminus S$, then \eqref{BU_system} implies $b=-F(y)$, which contradicts the fact that $-b\notin F(S)$ by Corollary~\ref{NS_corollary}(ii). Hence, $x\in S$. Similarly, $x+a\in S$.
	
	If $y, y+a \in S$, then \eqref{BU_system} implies 
	$$
	f(x)-f(y) = f(x+a)-f(y+a) = \frac{b}{2},
	$$ 
	which reduces to $f(x+a)-f(x)=f(y+a)-f(y)$. Since $f$ is PN, we get $x=y$, which contradicts $b\ne 0$.
	
	If $y, y+a \in \Fq \setminus S$, then \eqref{BU_system} reduces to 
	$$
	F(x) = F(x+a)=b,
	$$ 
	which contradicts Corollary \ref{NS_corollary} (i).
	
	If $y\in S$ and $y+a \in \Fq\setminus S$, then there is at most one $x\in S$ satisfying $F(x+a)=b$, by Corollary \ref{NS_corollary}(i). For such $x$, there is at most one $y\in S$ such that $F(y) = F(x)-b$, by Corollary \ref{NS_corollary}(i). Hence, there is at most one solution of \eqref{BU_system} in this case.
	Similarly, there is at most one solution of \eqref{BU_system} satisfying $y\in \Fq\setminus S$ and $y+a \in  S$.
	
	Therefore, we obtain $\beta_F(a,b)\le 2$, as desired.
\end{proof}

We next investigate the differential properties of $F$. In particular, we show that $F$ is locally-APN and determine its differential uniformity. To this end, we count the number of solutions of
\begin{equation}\label{DU_eqn}
	b=F(x+a)-F(x) = f(x+a)(1+\chi(x+a))-f(x)(1+\chi(x)).
\end{equation}

\begin{theorem}\label{DU_theorem}
	Let $q\equiv 3\pmod{4}$ and let
	$$F(x)=f(x)(1+\chi(x))$$
	be a function on $\Fq$ where $f(x)$ is an even PN function on $\Fq$ with $f(0)=0$. Then,\\
	(i) $\Max_{b\in\Fqmul}\delta_F(a,b)\le2$ for all $a\in\Fqmul$.\\
	(ii) $\delta_F(a,0)=\frac{q+1}{4}$ for all $a\in\Fqmul$.\\
	(iii) In particular, $F$ is locally-APN with differential uniformity $\delta_F=\frac{q+1}{4}$.
\end{theorem}

\begin{proof}
	(i) Let $a, b\in\Fqmul$.\\
	If $x, x+a\in S$, then \eqref{DU_eqn} reduces to 
	$$
	f(x+a)-f(x) = \frac{b}{2}.
	$$
	Since $f$ is PN, there is at most one solution of the above equation.
	
	If $x,x+a\in\Fq\setminus S$, then \eqref{DU_eqn} implies $b=0$, which contradicts $b\ne0$.
	
	If $x\in S$ and $x+a\in\Fq\setminus S$, then \eqref{DU_eqn} reduces to $F(x)=-b$. By Corollary~\ref{NS_corollary}(i), there is at most one solution in this case. Moreover, such a solution can exist only if $-b\in F(S)$.
	
	If $x\in\Fq\setminus S$ and $x+a\in S$, then \eqref{DU_eqn} reduces to $F(x+a)=b$. By Corollary~\ref{NS_corollary}(i), there is at most one solution in this case. Moreover, such a solution can exist only if $b\in F(S)$.
	
	By Corollary~\ref{NS_corollary}(ii), the last two cases cannot both yield solutions for fixed $a$ and $b$. Therefore, $\delta_F(a,b)\le2$.
	
	\medskip
	\noindent (ii) Let $a\in \Fqmul$ and $b=0$. Then, \eqref{DU_eqn} reduces to
	\begin{equation}\label{DU_eqn b=0}
		F(x) = f(x)(1+\chi(x)) = f(x+a)(1+\chi(x+a)) = F(x+a).
	\end{equation}
	If $x,x+a\in S$, then \eqref{DU_eqn b=0} implies $F(x)=F(x+a)$, which contradicts Corollary \ref{NS_corollary}(i), since $a\ne 0$.
	
	Since $F(x)=0$ if and only if $x\in\Fq\setminus S$, \eqref{DU_eqn b=0} holds if and only if both $x$ and $x+a$ belong to $\Fq\setminus S$.
	For $x\notin\{0,-a\}$, this condition is equivalent to $x\in S_{11}(a)$. Moreover, since $\chi(-a)=-\chi(a)$, exactly one of $x=0$ and $x=-a$ satisfies \eqref{DU_eqn b=0}. Therefore, by Proposition~\ref{Sset num of elts}, we obtain
	$$
	\delta_F(a,0) = \#S_{11}(a) +1 = \frac{q+1}{4}.
	$$
	
	\noindent (iii) When $q\ge7$, the above results immediately imply that $\delta_F=\frac{q+1}{4}$. When $q=3$, the values of $F$ at $0$, $1$, and $-1$ are $0$, $c$, and $0$, respectively, where $c=2f(1)\ne0$. Thus, for each $a\in\Fqmul$, the derivative $F(x+a)-F(x)$ takes the three distinct values $0$, $c$, and $-c$ exactly once each. Hence, $\delta_F=1=\frac{q+1}{4}$ when $q=3$, which completes the proof.
\end{proof}

\section{Examples and Computational Results}\label{sec_experiments}

In this section, we investigate the cryptographic properties of $F(x)=f(x)(1+\chi(x))$ for several known families of even PN functions $f$. We present computational results on the differential and boomerang spectra obtained using SageMath. We also discuss some equivalence relations among the resulting functions and their implications for the differential and boomerang spectra.

The differential spectrum of $F$ is defined as $DS_F=\{\omega_i\}_{i=0}^{\delta_F}$, where
\begin{equation*}
	\omega_i = \#\{(a,b) \in \Fqmul \times \Fq : \delta_F(a,b)=i\}. 
\end{equation*} 

The boomerang spectrum of $F$ is defined as $BS_F=\{\nu_i\}_{i=0}^{\beta_F}$, where
\begin{equation*}
	\nu_i = \#\{ (a,b)\in \Fqmul \times \Fqmul : \beta_F(a,b)=i\}.
\end{equation*}

\subsection{For Ding-Yuan PN Functions}

Let 
$$f_{\lambda}(x) = x^{10} - \lambda x^6 - \lambda^2 x^2$$
be a Ding-Yuan PN function, where $q=3^n$ with $n$ odd, and $\lambda \in \Fqmul$ \cite{DY06}, and 
$$F_{\lambda}(x) = f_{\lambda}(x) (1+\chi(x)).$$
In this subsection, we investigate the differential and boomerang spectra of \(F_\lambda\) through computational experiments. We first establish the following linear equivalence relation.	

\begin{prop}\label{prop_DY_equiv}
	Let $\lambda, \lambda' \in \Fqmul$ where $q=3^n$ with $n$ odd. If $\chi(\lambda) = \chi(\lambda')$, then $F_{\lambda}$ and $F_{\lambda'}$ are linearly equivalent.
\end{prop}

\begin{proof}
	Let $t\in \Fqmul$ with $\chi(t)=1$. Observe that
	\begin{align*}
		F_{t^4\lambda}(tx) &= \left((tx)^{10} - t^4\lambda(tx)^6 - (t^4\lambda)^2(tx)^2\right)\left( 1+\chi(tx)\right)\\
		& = t^{10}\left( x^{10}-  \lambda x^6 - \lambda^2 x^2\right) (1+\chi(x)) = t^{10}F_{\lambda}(x).
	\end{align*}
	Hence, $F_{t^4\lambda}$ is linearly equivalent to $F_{\lambda}$. Since $\chi(\lambda) = \chi(\lambda')$, $\frac{\lambda'}{\lambda} = s^2$ for some $s\in \Fqmul$. Let $u = s^{\frac{q+1}{4}}$. Then, $u^4 =  s^{q+1} = s^2 = \frac{\lambda'}{\lambda}$. Since $\chi(-1)=-1$, exactly one of $u$ and $-u$ is a square in $\Fq$. Choosing $t$ from $\{u, -u\}$ with $\chi(t)=1$, we obtain $t^4  = \frac{\lambda'}{\lambda}$, which completes the proof.
\end{proof}

By Proposition \ref{prop_DY_equiv}, it suffices to consider the two cases $\chi(\lambda)=1$ and $\chi(\lambda)=-1$. Table~\ref{table_ds_dy} presents the computed values of $\omega_0$, $\omega_1$, and $\omega_2$ in $DS_{F_\lambda}$ for these two cases and odd $3 \le n \le 9$. As shown in Theorem \ref{DU_theorem}, we have $\omega_{\frac{q+1}{4}}=q-1$, which is omitted from the table for readability.

The computational results in Table~\ref{table_ds_dy} suggest that $F_\lambda$ is CCZ-inequivalent to functions satisfying the reduction property \eqref{locallyapn_cordef_eqn}, including power functions and Ness--Helleseth-type binomials of the form $x^r (1+\chi(x))$. Indeed, for any function satisfying \eqref{locallyapn_cordef_eqn}, all DDT rows indexed by $a\in\Fqmul$ have the same value distribution, and hence every entry count in its differential spectrum is divisible by $q-1$. However, the computed values of $\omega_2$ in Table~\ref{table_ds_dy} are not divisible by $q-1$. Since the differential spectrum is CCZ-invariant, this establishes CCZ-inequivalence for the tested values $n=3,5,7,9$. We conjecture that this inequivalence holds for all odd $n\ge3$. Moreover, the differential spectra for $\chi(\lambda)=1$ and $\chi(\lambda)=-1$ are distinct for each tested value of $n$, showing that these two classes are CCZ-inequivalent over the corresponding finite fields.

\begin{table}[ht]
	\centering
	\begin{tabular}{ccccc}
		\hline
		$n$ & $\chi(\lambda)$ & $\omega_0$ & $\omega_1$ & $\omega_2$ \\
		\hline
		$3$ & $1$  & 252 & 328 & 96 \\
		& $-1$ & 216 & 400 & 60 \\
		\hline
		$5$ & $1$  & 21820 & 29444 & 7300 \\
		& $-1$ & 21920 & 29244 & 7400 \\
		\hline
		$7$ & $1$  & 1790208 & 2391736 & 596652 \\
		& $-1$ & 1791552 & 2389048 & 597996 \\
		\hline
		$9$ & $1$  & 145252800 & 193710964 & 48417360 \\
		& $-1$ & 145259676 & 193697212 & 48424236 \\
		\hline
	\end{tabular}
	\caption{$\omega_0$, $\omega_1$ and $\omega_2$ in $DS_{F_\lambda}$ for odd
		$3\le n\le 9$.}
	\label{table_ds_dy}
\end{table}

Similarly, Table~\ref{table_bs_dy} presents the computed boomerang spectra of $F_\lambda$ for $\chi(\lambda)=\pm1$ and odd $3\le n\le7$.

\begin{table}
	\begin{center}
		\begin{tabular}{ccccc}
			\hline $n$ & $\chi(\lambda)$ & $\nu_0$ & $\nu_1$ & $\nu_2$ \\
			\hline
			$3$ & $1$  & 508 & 144 & 24 \\
			& $-1$ & 556 & 120 & 0 \\
			\hline
			$5$ & $1$  & 44824 & 12880 & 860 \\
			& $-1$ & 44704 & 12920 & 940 \\
			\hline
			$7$ & $1$  & 3660360 & 1043168 & 75068 \\
			& $-1$ & 3657672 & 1045856 & 75068 \\
			\hline
		\end{tabular}
		\caption{Boomerang spectrum of $F_\lambda$ when $3\le n \le 7$ odd}\label{table_bs_dy}
	\end{center}
\end{table}

\subsection{For Kyureghyan-\"Ozbudak PN Functions}

In \cite{KO12}, Kyureghyan and \"Ozbudak investigated the planarity of functions of the form 
$$
f_\alpha(x) = x\left(\tr_q^{q^3}(x) - \frac{\alpha}{2} x\right)
$$ 
over $\F_{q^3}$, where $\tr_q^{q^3}(x) = x + x^q + x^{q^2}$ is the trace function from $\F_{q^3}$ to $\Fq$. In particular, they proved that $f_\alpha $ is PN when $\alpha =2, 4$. In this subsection, we investigate the differential and boomerang properties of $F_\alpha(x)=f_\alpha(x)(1+\chi(x))$, where $\chi$ is the quadratic character in $\F_{q^3}$, for these two values of $\alpha$ through computational experiments. We first show that $F_2$ is linearly equivalent to the function $x^{q+1}(1+\chi(x))$, which belongs to the class investigated in \cite{KKKK27}.

\begin{prop}\label{prop_KO_equiv}
	Let $G(x) = x^{q+1}(1+\chi(x))$ be defined over $\F_{q^3}$. Then, $F_2(x) = x(x^{q^2}+x^q)(1+\chi(x))$ is linearly equivalent to $G(x)$.
\end{prop}
\begin{proof} 
	Let $L(x) = x^{q^2}+x$. Since $q$ is odd, $L(x)$ is an $\Fq$-linear permutation of $\F_{q^3}$. Moreover, we have
	\begin{align*}
		(L\circ G)(x) &= (x^{q+1})^{q^2}(1+\chi(x))^{q^2} + x^{q+1}(1+\chi(x))\\
		&=x^{q^2+1}(1+\chi(x)^{q^2}) +x^{q+1}(1+\chi(x))\\
		& = (x^{q^2+1}+x^{q+1})(1+\chi(x)) = F_2(x),
	\end{align*}
	which completes the proof.
\end{proof}

In view of Proposition~\ref{prop_KO_equiv}, we focus on the case $\alpha=4$ in the remainder of this subsection. Table~\ref{table_ds_ko} presents the computed differential spectra of $F_4$ for $3\le q\le 31$ with $q\equiv 3\pmod{4}$. In each case, the computation also yields $\omega_{\frac{q^3+1}{4}}=q^3-1$, in agreement with  the theoretical result in Theorem \ref{DU_theorem}. These values are omitted from the table for readability. For each value of $q$ in Table~\ref{table_ds_ko}, the computed value of $\omega_2$ is not divisible by $q^3-1$. Thus, as in the preceding subsection, $F_4$ is CCZ-inequivalent to functions satisfying \eqref{locallyapn_cordef_eqn}, including power functions and Ness--Helleseth-type binomials, for these values of $q$. It is worth noting that $f_4$ is EA-equivalent to the Gold function $x^{q+1}$, as shown in \cite{KO12}. In fact, we can easily show that they are linearly equivalent. Let $H(x)=x^{q+1}$, $M(x)=x+x^{q^2}$, and $A(x)=2(x+x^q)$. Then,
$$
f_4(M(x))=2x^q(x+x^{q^2})=A(H(x)).
$$
Since both $M$ and $A$ are linear permutations on $\F_{q^3}$, $f_4$ and $H$ are linearly equivalent. However, the differential spectra in Table~\ref{table_ds_ko} show that $F_4$ is CCZ-inequivalent to $x^{q+1}(1+\chi(x))$ for all tested values of $q$. Thus, linear equivalence of even PN functions does not necessarily imply CCZ-equivalence of the corresponding functions obtained through our construction.

\begin{table}[ht]
	\centering
	\begin{tabular}{cccc}
		\hline
		$q$ &  $\omega_0$ & $\omega_1$ & $\omega_2$ \\
		\hline
		$3$  & 252 & 328 & 96 \\
		$7$  & 43488 & 59058 & 14418 \\
		$11$ & 664120 & 882220 & 222560 \\
		$19$ & 17639964 & 23506848 & 5885352 \\
		$23$ & 55543664 & 73921034 & 18546858 \\
		$27$ & 145444884 & 193326796 & 48609444 \\
		$31$ & 332954910 & 443380410 & 111108780 \\
		\hline
	\end{tabular}
	\caption{$\omega_0$, $\omega_1$ and $\omega_2$ in $DS_{F_4}$ for 
		$3\le q\le 31$ with $q\equiv 3 \pmod{4}$.}
	\label{table_ds_ko}
\end{table}

Table~\ref{table_bs_ko} presents the computed boomerang spectra of $F_4$ for 
$q=3,7,11$.

\begin{table}[ht]
	\centering
	\begin{tabular}{cccc}
		\hline
		$q$ &  $\nu_0$ & $\nu_1$ & $\nu_2$ \\
		\hline
		$3$  & 520 & 120 & 36 \\
		$7$  & 90180 & 24732 & 2052 \\
		$11$ & 1352240 & 388200 & 28460 \\
		\hline
	\end{tabular}
	\caption{Boomerang spectrum of $F_4$ for 
		$q=3,7,11$.}
	\label{table_bs_ko}
\end{table}

\subsection{For Chen-Mesnager PN Functions}

In \cite{CM24}, Chen and Mesnager characterized planar functions of the form $\tr_q^{q^3}(ax^{q+1})+L(x^2)$ over $\F_{q^3}$, where $a\in \F_{q^3}^*$ and $L$ is a linearized polynomial. For our computational experiments, we restrict our attention to the simplest choice $L(x) =cx$ with $c \in \F_{q^3}^*$. Kyureghyan and Tan~\cite{KT09} obtained planar functions of this form
for certain choices of $a$ and $c$. Specifically, by taking $L(x)=N(a)a^{-2q}x$ in \cite[Theorem 9]{CM24}, we obtain the even PN function
$$
f_a(x)=\tr_q^{q^3}(ax^{q+1})+\frac{N(a)}{a^{2q}}x^2,
\qquad a\in\F_{q^3}^*,
$$
where $N(a)=a^{1+q+q^2}$ denotes the norm from $\F_{q^3}$ to $\Fq$. Indeed, the chosen $L$ is a linear permutation satisfying $L(a^{2q})=N(a)$, as required by the theorem. 

Define $F_a(x) = f_a(x) (1+\chi(x))$, where $\chi$ is the quadratic character in $\F_{q^3}$. We first show that all functions $F_a$ with $a\in\F_{q^3}^*$ are linearly equivalent.

\begin{prop}\label{prop_CM_equiv}
	Let $q\equiv 3\pmod{4}$ and $a, a' \in \F_{q^3}^*$. Then, $F_a$ and $F_{a'}$ are linearly equivalent. 
\end{prop}

\begin{proof}
	First, suppose that $a' = \frac{sa}{t^{q+1}}$ for some $t\in \F_{q^3}^*$ and $s\in \Fqmul$. We show that 
	$$
	f_{a'}(tx) = sf_a(x)
	$$
	for all $x\in \F_{q^3}$. Indeed, 
	\begin{align*}
		f_{a'}(tx) &= \tr\left( a'(tx)^{q+1}\right) + \frac{N(a')}{a'^{2q}}(tx)^2\\
		&=\tr\left( a't^{q+1}x^{q+1}\right) + a'^{q^2-q+1}t^2x^2\\
		&= \tr\left(asx^{q+1}\right) +  \frac{s^{q^2-q+1}a^{q^2-q+1}}{t^{q^3+1}}t^2x^2\\
		&=s\tr\left(ax^{q+1}\right) + s\frac{N(a)}{a^{2q}}x^2 = sf_a(x).
	\end{align*}
	We now show that such $s$ and $t$ can always be chosen with $\chi(t)=1$ and $s\in \Fqmul$ satisfying 
	$$
	a' = \frac{sa}{t^{q+1}}
	$$ 
	for every $a, a'\in \F_{q^3}^*$. Let $s=1$ if $\frac{a}{a'}$ is a square in $\F_{q^3}$ and $s=-1$ if  $\frac{a}{a'}$ is not a square in $\F_{q^3}$. Then, $t' = \frac{sa}{a'}$ is a square. Since
	$
	\gcd\left(q+1,q^3-1\right) = \gcd(2,q+1)=2$
	and $q^3\equiv 3\pmod{4}$, we know that $\frac{q^3-1}{2}$ is odd and $\gcd\left( q+1, \frac{q^3-1}{2} \right)=1$. Thus, the map $t \mapsto t^{q+1}$ is a permutation on the set of nonzero squares in $\F_{q^3}$ and hence there is $t\in \F_{q^3}$ with $\chi(t)=1$ such that $t^{q+1} = t' = \frac{sa}{a'}$. Finally, we observe that
	\begin{equation*}
		F_{a'}(tx) = f_{a'}(tx)(1+\chi(tx)) = sf_a(x)(1+\chi(x)) = sF_a(x), 
	\end{equation*}
	which completes the proof.
\end{proof}

By Proposition~\ref{prop_CM_equiv}, it suffices to consider the case $a=1$. Table~\ref{table_ds_cm} presents the computed values of $\omega_0$, $\omega_1$, and $\omega_2$ in $DS_{F_1}$. As in the preceding subsections, our computations yield $\omega_{\frac{q^3+1}{4}}=q^3-1$, in agreement with the theoretical result in Theorem \ref{DU_theorem}. These values are omitted from the table for readability. For every value of $q$ in Table~\ref{table_ds_cm}, the computed value of $\omega_2$ is not divisible by $q^3-1$. Hence, $F_1$ is CCZ-inequivalent to functions satisfying \eqref{locallyapn_cordef_eqn}, as discussed in the preceding subsections. Moreover, comparison with Table~\ref{table_ds_ko} shows that $F_1$ is also CCZ-inequivalent to the function $F_4$ considered in the previous subsection for all tested values of $q$. Furthermore, comparison with Table~\ref{table_ds_dy} establishes CCZ-inequivalence between $F_1$ and both classes of Ding--Yuan-based functions for $q=3$ and $27$.

It is interesting to note that
\[
f_1(x)=\tr_q^{q^3}(x^{q+1})+x^2
=(x+x^{q^2})^{q+1}.
\]
Since $L(x)=x+x^{q^2}$ is a linear permutation of $\F_{q^3}$, the underlying PN function $f_1$ is also linearly equivalent to the Gold function $x^{q+1}$. Thus, although the three underlying PN functions are linearly equivalent, the corresponding functions $F_1$, $F_4$, and $x^{q+1}(1+\chi(x))$ are pairwise CCZ-inequivalent for all values of $q$ in Table~\ref{table_ds_cm}.

\begin{table}[ht]
	\centering
	\begin{tabular}{cccc}
		\hline
		$q$ &  $\omega_0$ & $\omega_1$ & $\omega_2$ \\
		\hline
		$3$  & 264 & 304 & 108 \\
		$7$  & 43812 & 58410 & 14742 \\
		$11$ & 663760 & 882940 & 222200 \\
		$19$ & 17652600 & 23481576 & 5897988 \\
		$23$ & 55572704 & 73862954 & 18575898 \\
		$27$ & 145551120 & 193114324 & 48715680 \\
		$31$ & 332841330 & 443607570 & 110995200 \\
		\hline
	\end{tabular}
	\caption{$\omega_0$, $\omega_1$ and $\omega_2$ in $DS_{F_1}$ for 
		$3\le q\le 31$ with $q\equiv 3 \pmod{4}$.}
	\label{table_ds_cm}
\end{table}

Table~\ref{table_bs_cm} presents the computed boomerang spectra of $F_1$ for 
$q=3,7,11$.

\begin{table}[ht]
	\centering
	\begin{tabular}{cccc}
		\hline
		$q$ &  $\nu_0$ & $\nu_1$ & $\nu_2$ \\
		\hline
		$3$  & 496 & 144 & 36 \\
		$7$  & 89172 & 26100 & 1692 \\
		$11$ & 1352660 & 388080 & 28160 \\
		\hline
	\end{tabular}
	\caption{Boomerang spectrum of $F_1$ for $q=3,7,11$.}
	\label{table_bs_cm}
\end{table}

\section{Conclusion}\label{sec_conclusion}

In this paper, we extended our previous study of the functions $F_r(x)=x^r(1+\chi(x))$ to a more general class of functions of the form $F(x)=f(x)(1+\chi(x))$, where $f$ is an even PN function with $f(0)=0$. We proved that when $q\equiv3\pmod{4}$, such functions are locally-APN and have boomerang uniformity at most $2$. We also investigated their differential and boomerang spectra for several known classes of even PN functions through computational experiments. These computational results also establish that several of the resulting functions are CCZ-inequivalent to functions of the form $F_{r,u}(x)=x^r(1+u\chi(x))$ for the tested field sizes. Furthermore, our computational results demonstrate that linearly equivalent even PN functions can give rise to CCZ-inequivalent functions under this construction.

Although we have established general results on the differential and boomerang uniformities of $F$, its exact differential and boomerang spectra remain to be determined in general. A natural direction for future research is to theoretically determine these spectra for particular classes of even PN functions, including those considered in our computational experiments.

\medskip
\noindent\textbf{Funding.}
 Namhun Koo was supported by Basic Science Research Program through
the National Research Foundation of Korea (NRF) funded by the Ministry of Education (No. RS-2026-25575984).
Soonhak Kwon was supported by Basic Science Research Program through
the National Research Foundation of Korea (NRF) funded by the Ministry of Education (No. RS-2019-NR040081).

\medskip
\noindent\textbf{Data availability.}
No external datasets were used in this study. All computational results are presented in Section~\ref{sec_experiments}.

\medskip
\noindent\textbf{Author Contributions.} 
Namhun Koo and Soonhak Kwon contributed to the theoretical development of the results.
Minwoo Ko and Byunguk Kim contributed to the computational aspects of the study.
Namhun Koo wrote the main manuscript text.
All authors reviewed the manuscript.

\section*{Declarations}

\noindent\textbf{Competing interests.}
The authors declare no competing interests.

\end{document}